\documentclass[11pt]{article}

\usepackage{amsmath,amssymb,amsthm,mathtools}
\usepackage{mathrsfs}
\usepackage{indentfirst}
\usepackage{microtype}
\usepackage[numbers,sort&compress]{natbib}
\usepackage[colorlinks=true,linkcolor=blue,citecolor=blue,urlcolor=blue]{hyperref}

\newtheorem{definition}{Definition}[section]
\newtheorem{theorem}[definition]{Theorem}
\newtheorem{lemma}[definition]{Lemma}
\newtheorem{corollary}[definition]{Corollary}
\newtheorem{proposition}[definition]{Proposition}
\newtheorem{remark}{Remark}[section]

\newtheorem*{availability of data and material}{Availability of Data and Material}
\newtheorem*{conflict of interest}{Conflict of interest}

\newcommand{\F}{\mathbb F}

\begin{document}
\baselineskip=19pt

\title{A complete characterization of permutation Dickson polynomials of the second kind over prime fields }
\author{Xuan Pang$^a$, Pingzhi Yuan$^a$$^*$ \\
\small \it  $^a$School of Mathematical Sciences, South China Normal University, \\
\small \it  Guangzhou, 510631, P. R. China\\
}
\date{}
\maketitle

\begin{abstract}
Let $p$ be an odd prime and let $a\in\F_p^*$ be a nonsquare. We study the permutation properties of the Dickson polynomials $E_n(X,a)$ of the second kind. Over the prime field $\mathbb F_p$, we prove a conjecture of Qu and Ding: $E_n(X,a)$ permutes $\mathbb F_p$ if and only if $n+1\equiv\pm2\pmod{p-1}$ and $n+1\equiv\pm2\pmod{p+1}$. Combined with Cohen's characterization for square parameters in odd characteristic and Qu and Ding's result in characteristic two, this result completes the classification of permutation Dickson polynomials of the second kind over all prime fields.


\end{abstract}

\section{Introduction}

Let $\F_q$ be the finite field of characteristic $p$ with $q$ elements. A polynomial $f(x)\in\F_q[x]$ is called a \emph{permutation polynomial} (PP for short) of $\F_q$ if the map $x\mapsto f(x)$ is a bijection on $\F_q$. PPs over finite fields have important applications  in various areas, including coding theory \cite{laigle2007permutation,ding2013cyclic,ding2014binary}, cryptography~\cite{rivest1978A,singh2020public}, and combinatorial designs~\cite{Ding2006designs}; see also~\cite{mullen2013handbook}.

Among the classical families of polynomials studied for their permutation properties, Dickson polynomials play an important role. Given a positive integer $n$ and a parameter $a\in\F_q$, the Dickson polynomials of the first and second kinds (DPFK and DPSK for short), denoted by $D_n(x,a)$ and $E_n(x,a)$, respectively, are defined by
\[
D_n(x,a)=\sum_{i=0}^{\lfloor n/2 \rfloor}\frac{n}{n-i}\binom{n-i}{i}(-a)^ix^{n-2i}
\]
and
\[
E_n(x,a)=\sum_{i=0}^{\lfloor n/2 \rfloor}\binom{n-i}{i}(-a)^ix^{n-2i},
\]
where $\lfloor n/2 \rfloor$ denotes the greatest integer less than or equal to $n/2$. When $a=0$,  both polynomials reduce to the monomial $x^n$, which permutes $\mathbb{F}_q$ if and only if $\gcd(n,q-1)=1$. For~$a\ne0$,
the permutation behavior of the two kinds of Dickson polynomials differs significantly. In particular, Dickson~\cite{Dickson2003} established a complete necessary and sufficient condition for DPFK to permute $\F_q$. This condition is that $\gcd(n,q^2-1)=1$. In contrast, no simple explicit characterization exists for the permutation behavior of DPSK over $\mathbb{F}_q$.


Matthews~\cite{Matthews} investigated the permutation properties of $E_n(x,1)$ and established  the following sufficient condition: if $q=p^k$ is odd and $n$ satisfies the system of congruences
\begin{equation}\label{congruence_condition}
\begin{cases}
n+1\equiv\pm2\pmod p,\\
n+1\equiv\pm2\pmod{\dfrac{q-1}{2}},\\
n+1\equiv\pm2\pmod{\dfrac{q+1}{2}},
\end{cases}
\end{equation}
then $E_n(x,1)$ is a PP of $\mathbb F_q$.  In general, these conditions are not necessary. Indeed, when $q=p^e$ with $p\in\{3,5\}$ and $e>1$, there are known examples of DPSK $E_n(x,1)$ that do not satisfy these conditions; see~\cite{JamesLidl,Mullen,Coulte02on}. However, for an odd prime $q=p$, Cohen~\cite{Cohen} proved that they are also necessary. 
Thus, the permutation behavior of $E_n(x,1$) over prime fields of odd characteristic is completely characterized by~\eqref{congruence_condition}. Furthermore, if $a=c^2$ for some $c\in\mathbb F_q^*$, then the homogeneity relation
$E_n(cx,a)=c^nE_n(x,1)$ reduces the permutation problem
for $E_n(x,a)$ to that for $E_n(x,1)$. Therefore, a complete characterization is available for the permutation properties of $E_n(x,a)$ over $\F_p$ for all nonzero square $a$.

The situation is different when $a$ is a nonsquare in $\F_p$, since the above reduction to the parameter-one case is no longer available. Earlier, Henderson~\cite{Henderson97} obtained restrictions on the permutation behavior of DPSK by using their factorization properties, including the case of nonsquare parameters. This case was further investigated by Qu and Ding~\cite{QuDing} in their study of the permutation properties of DPSK over the residue class rings $\mathbb Z_m$. In particular, for an odd prime $p$ and a nonsquare $a\in\mathbb Z_p$, they showed that the congruence conditions
\begin{equation}\label{congruence_conjecture}
\begin{cases}
n+1\equiv\pm2\pmod{p-1},\\
n+1\equiv\pm2\pmod{p+1}
\end{cases}
\end{equation}
are sufficient for $E_n(x,a)$ to permute $\mathbb Z_p$. They further conjectured that these conditions are also necessary (Conjecture 2.4 in~\cite{QuDing}). Since $\mathbb Z_p$ is isomorphic to $\F_p$, this conjecture is precisely a characterization problem for DPSK with nonsquare parameters over prime fields.

The main purpose of this paper is to settle the above conjecture and thereby complete the characterization of the permutation properties of DPSK over prime fields of odd characteristic. Our approach is inspired by Cohen's work~\cite{Cohen}. A key idea in his proof is the substitution $x=u+u^{-1}$. Considering the quadratic equation $u^2-xu+1=0$, one may partition $\mathbb{F}_q$ into three disjoint subsets according to whether $x^2-4$ is zero, a nonzero square, or a nonsquare in $\mathbb{F}_q$. More precisely, these subsets are
$S_1=\{u+u^{-1}:u\in\F_q^*\setminus\{\pm1\}\}$,
$S_2=\{u+u^{-1}:u\in\F_{q^2}^*\setminus\{\pm1\}, u^{q+1}=1\}$
and $S_3=\{\pm2\}$, so that $\F_q=S_1\uplus S_2\uplus S_3$. This substitution is particularly useful because, for $u\in\mathbb F_{q^2}^*\setminus\{\pm1\}$, it gives the functional identity
\begin{align}\label{eq:E_n(x,1)}
E_n(x,1)=E_n(u+u^{-1},1)=\frac{u^{n+1}-u^{-(n+1)}}{u-u^{-1}},
\end{align}
This identity expresses $E_n(x,1)$ in terms of powers of $u$, allowing its permutation properties to be studied through the multiplicative orders of $u$ and the congruence properties of the exponent $n+1$. Although this substitution was originally constructed for $a=1$, its core idea can be adapted to nonsquare parameters by passing to a trace-zero subspace of $\F_{q^2}$, as detailed in Section~2.

The remainder of this paper is organized as follows.
In Section~2, we introduce the trace-zero subspace and
establish several preliminary results.
In Section~3, we prove the conjecture of Qu and Ding,
thereby completing the characterization of permutation properties of DPSK over odd prime fields. Section~4 concludes the paper.

\section{Preliminaries}

Throughout this section, let $q$ be an odd prime power and let $a\in\F_q^*$ be a nonsquare. Choose $c\in\F_{q^2}$ such that $c^2=a$. Since $a$ is a nonsquare, we have $c\notin\F_q$, and hence $c^q=-c$.

We first introduce the trace-zero subspace $V=\{y\in\mathbb F_{q^2}:y^q=-y\}$. We claim that $V=c\F_q$. Indeed, since $c^q=-c$, we have $c\F_q\subseteq V$. Conversely, if $y\in V$, then $(y/c)^q=y/c$, so $y/c\in\mathbb F_q$, which implies $V\subseteq c\F_q$. Thus, multiplication by
$c$ defines a bijection between $\F_q$ and $V$. This observation allows us to reduce the permutation problem for $E_n(x,a)$ over $\F_q$ to the permutation behavior of $E_n(x,1)$ on $V$, as stated in the following lemma.

\begin{lemma}\label{lem:permutation_equiv}
Let $q$ be odd, $a\in\F_q^*$ be a nonsquare, and $n$ be
a positive odd integer. Then $E_n(x,a)$ permutes $\F_q$
if and only if $E_n(x,1)$ induces a permutation of $V$.
\end{lemma}
\begin{proof}
Since $n$ is odd, for every $y\in V$ we have $E_n(y,1)^q=E_n(y^q,1)=E_n(-y,1)=-E_n(y,1)$. Thus, $E_n(x,1)$ maps $V$ into itself. Next, consider the maps $\phi,\psi:V\to\mathbb F_q$ defined by $\phi(y)=cy,$
and $\psi(y)=c^ny$, where $c^2=a$. Since $V=c\F_q$ and $n$ is odd, we have $cV=c^2\F_q=a\F_q=\mathbb F_q$ and $c^nV=c^{n+1}\F_q=a^{(n+1)/2}\F_q=\F_q$.
Therefore, both $\phi$ and $\psi$ are bijections. Finally, by the homogeneity of Dickson polynomials,
$E_n(cy,a)=E_n(cy,c^2)=c^nE_n(y,1)$. Therefore,
$E_n(x,a)|_{\F_q}\circ\phi=\psi\circ E_n(x,1)|_V$. Since $\phi$ and $\psi$ are bijections, it follows that $E_n(x,a)$ permutes $\mathbb F_q$ if and only if $E_n(x,1)|_V$ permutes $V$. This completes the proof.
\end{proof}

Lemma~\ref{lem:permutation_equiv} reduces the study of permutation behavior of $E_n(x,a)$ over $\F_q$ to that of $E_n(x,1)$ on $V$. Recall that the functional identity~\eqref{eq:E_n(x,1)} allows us to express the values of $E_n(x,1)$ in terms of powers of $u$ under the substitution $x=u+u^{-1}$. This suggests representing the elements of $V$ in the same form. For each $y\in V$, consider the quadratic equation $u^2-yu+1=0$, with roots  $u$ and $u^{-1}$. Since $y^q=-y$, the two roots satisfy either $u^q=-u$ or $u^q=-u^{-1}$, equivalently,  $u^{q-1}=-1$ or $u^{q+1}=-1$.  This motivates us to define $S_{q-1}$ and  $S_{q+1}$ as follows:
\begin{align*}
S_{q-1}= \{u+u^{-1}:u\in \mathbb F_{q^2}^*,\ u^{q-1}=-1 \},\\
S_{q+1}= \{u+u^{-1}:u\in \mathbb F_{q^2}^*,\ u^{q+1}=-1 \}.
\end{align*}

In the following lemma, we give the decomposition of $V$ and the cardinalities of its two subsets.

\begin{lemma}\label{lem:trace-line}
Let $q$ be odd, and let $V=\{y\in\F_{q^2}:y^q=-y\}$. For each $m\in\{q-1,q+1\}$, define $\Omega_m=\{u\in\F_{q^2}^*:u^m=-1\}$, and $S_m=\{u+u^{-1}:u\in\Omega_m\}$. Then the following hold:

(i) $V=S_{q-1}\uplus S_{q+1}$.

(ii) For each $m\in\{q-1,q+1\}$,
the map $\sigma_m:\Omega_m\to S_m$ defined by $\sigma_m(u)=u+u^{-1}$ is exactly two-to-one. In particular, $|S_m|=m/2$. Moreover, $-\Omega_m=\Omega_m$ and $-S_m=S_m$.
\end{lemma}

\begin{proof}
We first show that $S_m\subseteq V$ for $m\in\{q-1,q+1\}$.
If $u\in\Omega_{q-1}$, then $u^q=-u$, and hence $(u+u^{-1})^q=-u-u^{-1}$. Similarly, if $u\in\Omega_{q+1}$, then $u^q=-u^{-1}$, which also gives $(u+u^{-1})^q=-u-u^{-1}$. Thus, $S_{q-1}\cup S_{q+1}\subseteq V$.

Conversely, take $y\in V$. Since $y^q=-y$ and $q$ is odd, we have $y\neq \pm 2$, so $y^2-4\in\F_q^*$. Consider the quadratic equation $X^2 - yX + 1 = 0$. Every nonzero element of $\mathbb{F}_q$ is a square in $\mathbb{F}_{q^2}$, hence its discriminant $y^2-4$ is a square in $\mathbb{F}_{q^2}$. The equation therefore admits two distinct roots $u,u^{-1}\in\mathbb{F}_{q^2}^*$ satisfying $y=u+u^{-1}$. Now apply the Frobenius automorphism to the equation $u^2-yu+1=0$. Using $y^q=-y$, we get $u^{2q}+yu^q+1=0$. This shows that $u^q$ is a root of $X^2+yX+1=0$. Since $X^2+yX+1=(X+u)(X+u^{-1})$, it follows that $u^q=-u$ or $u^q=-u^{-1}$. Equivalently, $u^{q-1}=-1$ or $u^{q+1}=-1$. Therefore, $y\in S_{q-1}\cup S_{q+1}$. Combining this with $S_{q-1}\cup S_{q+1}\subseteq V$, we conclude that $V=S_{q-1}\cup S_{q+1}$.

We now claim that $S_{q-1}$ and $S_{q+1}$ are disjoint. Suppose, to the contrary, that there exists $y\in S_{q-1}\cap S_{q+1}$. Then there exist $u,v\in\mathbb F_{q^2}^*$ such that $u^{q-1}=-1$, $v^{q+1}=-1$, and
$u+u^{-1}=v+v^{-1}$. The latter equality implies $(u-v)(uv-1)=0$. Thus, either $v=u$ or $v=u^{-1}$. In either case, we obtain $u^{q+1}=-1$. Together with
$u^{q-1}=-1$, this gives $u^2=1$, and hence
$u^{q-1}=1$, a contradiction. Therefore, $S_{q-1}\cap S_{q+1}=\varnothing$. Therefore, $V=S_{q-1}\uplus S_{q+1}$. Thus part (i) is proved.

Finally, since $\F_{q^2}^*$ is cyclic of order $q^2-1$, the equation $u^m=-1$ has exactly $m$ solutions in $\F_{q^2}^*$ for each $m\in\{q-1,q+1\}$. Moreover, $u\ne\pm1$ for every $u\in\Omega_m$, since $m$ is even. For any $y\in S_m$, the equation $u+u^{-1}=y$ is equivalent to $u^2-yu+1=0$, which has exactly two distinct roots $u$ and $u^{-1}$.
Both roots belong to $\Omega_m$. Thus, $\sigma_m$ is exactly two-to-one, and so $|S_m|=|\Omega_m|/2=m/2$. Moreover, since $m$ is even, we have $(-u)^m=u^m=-1$ for every $u\in\Omega_m$. Thus, $-\Omega_m=\Omega_m$, and so
$-S_m=S_m$. This completes the proof.
\end{proof}

By Lemma~\ref{lem:trace-line}, every element of $V$ can be represented as $u+u^{-1}$, where $u$ belongs to either $\Omega_{q-1}$ or $\Omega_{q+1}$. Moreover, each element of $S_m$ has exactly two preimages in $\Omega_m$. This parametrization allows us to express sums over $V$ in terms of sums over the corresponding parameter sets.

In view of the above parametrization, it is convenient to introduce the following functions
$$L_j(u)=\frac{u^j-u^{-j}}{u-u^{-1}},
\qquad {\rm for~}u\in\mathbb F_{q^2}^*\setminus\{\pm1\}.$$
They satisfy the recurrence relation $L_0(u)=0$, $L_1(u)=1$, and $L_{j+1}(u)=(u+u^{-1})L_j(u)-L_{j-1}(u)$.
By~\eqref{eq:E_n(x,1)}, we have $E_n(u+u^{-1},1)=L_{n+1}(u)$.
Thus, the permutation property of $E_n(x,1)$ on $V$ can be studied through the corresponding expressions in powers of $u$.

\begin{lemma}[{\cite[Lemma 7.3]{Lidl}}] \label{lem:field_sum}
Let $\alpha_0,\alpha_1,\dots,\alpha_{q-1}$ be all elements of $\mathbb{F}_q$.  For any integer~$k$ with~$0\le k\le q-1$, we have
\[
\sum_{i=0}^{q-1}\alpha_i^k=
\begin{cases}
0 & \text{for } 0\le k\le q-2,\\
-1 & \text{for } k=q-1.
\end{cases}
\]
\end{lemma}

\begin{lemma}\label{lem:root_sum}
Let $m\in\{q-1,q+1\}$ and $\Omega_m=\{u\in\mathbb{F}_{q^2}^* : u^m=-1\}$. For any integer $j$,
\begin{equation*}\label{eq:geometric}
\sum_{u\in \Omega_m}u^j=
\begin{cases}
m(-1)^{j/m}, & m\mid j,\\
0, & m\nmid j.
\end{cases}
\end{equation*}
\end{lemma}
\begin{proof}
By definition, $\Omega_m$ consists of all roots of $u^m = -1$ in $\mathbb{F}_{q^2}^*$, and $|\Omega_m|=m$. Fix an element $u_0\in\Omega_m$, so $u_0^m=-1$. The full set of roots may be written as $u_0\omega^k$ for $k=0,1,\dots,m-1$, where $\omega\in\mathbb{F}_{q^2}^*$ is a primitive $m$-th root of unity.

If $m\mid j$, write $j=mt$. Then for every $u\in\Omega_m$, we have $u^j=(u^m)^t=(-1)^t$. Summing over all $m$ elements in $\Omega_m$, the total sum equals $m(-1)^t = m(-1)^{j/m}$.

If $m\nmid j$, $\sum_{u\in\Omega_m} u^j=\sum_{k=0}^{m-1}(u_0\omega^k)^j=u_0^j\sum_{k=0}^{m-1}(\omega^j)^k$.
Since $\omega$ is a primitive $m$-th root of unity and $m\nmid j$, we have $\omega^j\neq 1$. Hence,
$\sum_{k=0}^{m-1}(\omega^j)^k=\frac{1-(\omega^j)^m}{1-\omega^j}=\frac{1-(\omega^m)^j}{1-\omega^j}=0.$
It follows that $\sum_{u\in\Omega_m}u^j=0$.
\end{proof}

\section{DPSK over prime fields}

In this section, we prove the conjecture of Qu and Ding~\cite[Conjecture 2.4]{QuDing} concerning DPSK over prime fields. Although the sufficiency was already observed by Qu and Ding, we include a proof for completeness.

Throughout this section, let $p$ be an odd prime and
let $a\in\F_p^*$ be a nonsquare. We adopt the notation
introduced in Section~2 with $q=p$. In particular, we
write $V=\{y\in\F_{p^2}:y^p=-y\}$, and, for $m\in\{p-1,p+1\}$, $\Omega_m=\{u\in\F_{p^2}^*:u^m=-1\}$,
$S_m=\{u+u^{-1}:u\in\Omega_m\}$. By Lemma~\ref{lem:trace-line}, we have $V=S_{p-1}\uplus S_{p+1}$ with  $|S_{p-1}|=(p-1)/2$ and
$|S_{p+1}|=(p+1)/2.$

\begin{theorem}\label{thm:QD}
Let $p$ be an odd prime and let $a\in\F_p^*$ be a nonsquare. Then $E_n(x,a)$ permutes $\F_p$ if and only if~\eqref{congruence_conjecture} holds.
\end{theorem}

\begin{proof}
Put $N=n+1$. We first prove the necessity. Suppose that $E_n(x,a)$ permutes $\mathbb F_p$. Since $E_n(-x,a)=(-1)^nE_n(x,a)$, the integer $n$
must be odd. Thus, $N$ is even. For each $m\in\{p-1,p+1\}$, let $r_m$ be the unique integer such that $0\le r_m\le m/2$ and $N\equiv\pm r_m\pmod m$. Since both $N$ and $m$ are even, $r_{p-1}$ and $r_{p+1}$ are also even. Moreover, we can write $N=h_mm\pm r_m$ for some integer $h_m$.

Assume first that $p\geq5$. Since $E_n(x,a)$ permutes $\mathbb F_p$, by Lemma~\ref{lem:field_sum}, we have $\sum_{x\in\mathbb{F}_p}E_n(x,a)^2=\sum_{x\in\mathbb F_p}x^2=0.$ Recall that $c\in\mathbb F_{p^2}^*$ is chosen as in Section~2 such that $c^2=a$ and $c^p=-c$. In particular,
$V=c\mathbb F_p$, and the map $y\mapsto cy$ is a bijection from $V$ to $\mathbb F_p$. Using Lemmas~\ref{lem:permutation_equiv} and~\ref{lem:trace-line}, and the identity $E_n(u+u^{-1},1)=L_N(u)$, we obtain
\begin{equation}\label{eq:coeff_1}
\begin{aligned}
0=\sum_{x\in\mathbb F_p}E_n(x,a)^2
&=\sum_{y\in V}E_n(cy,a)^2=c^{2n}\sum_{y\in V}E_n(y,1)^2\\
&=c^{2n}\left(
\sum_{y\in S_{p-1}}E_n(y,1)^2+
\sum_{y\in S_{p+1}}E_n(y,1)^2
\right)\\
&=\frac{c^{2n}}{2}\left(
\sum_{u\in\Omega_{p-1}}L_N(u)^2+
\sum_{u\in\Omega_{p+1}}L_N(u)^2
\right).
\end{aligned}
\end{equation}

We now compute $\sum_{u\in\Omega_m}L_N(u)^2$ for $m\in\{p-1,p+1\}$. For any $u\in\Omega_m$, since $u^m=-1$ and $N=h_mm\pm r_m$, we have $L_N(u)^2=L_{r_m}(u)^2$. For $r_m>0$, note that $L_{r_m}(u)=u^{r_m-1}+u^{r_m-3}+\cdots+u^{1-r_m}$.
It follows that the constant coefficient of $L_{r_m}(u)^2$ is $r_m$. Furthermore, every exponent appearing in $L_{r_m}(u)^2$ has absolute value at most $2r_m-2<m$, since $r_m\leq m/2$. Thus, zero is the only exponent appearing in
$L_{r_m}(u)^2$ that is divisible by $m$. Then by Lemma~\ref{lem:root_sum}, all nonconstant terms vanish after summation over $\Omega_m$. Hence $\sum_{u\in \Omega_m}L_N(u)^2=mr_m$. The same identity clearly holds when~$r_m=0$.

Therefore, \eqref{eq:coeff_1} gives that $(p-1)r_{p-1}+(p+1)r_{p+1}\equiv0\pmod p$, so $r_{p-1}\equiv r_{p+1}\pmod p$. Since $0\leq r_{p-1}\leq(p-1)/2$ and $0\leq r_{p+1}\leq(p+1)/2$, both integers are strictly less than $p$. This implies $r_{p-1}=r_{p+1}$. For brevity, we denote $r_{p-1}=r_{p+1}=r$. If $r=0$, then $L_N(u)=L_0(u)=0$ for all $u\in\Omega_{p-1}\cup\Omega_{p+1}$, contradicting
the permutation property of $E_n(x,a)$ by Lemmas~\ref{lem:permutation_equiv} and \ref{lem:trace-line}. Therefore, $r$ is an even integer with $0<r\leq (p-1)/2$.

We next show that $r=2$. Suppose, to the contrary,
that $r\ge4$. Then $3\le r-1\le(p-3)/2$, which implies $p\ge11$. Choose $k$ to be the least positive even integer such that $p-1\leq k(r-1)$. By the minimality of $k$, we have $(k-2)(r-1)<p-1\le k(r-1)$. Thus, we may write $k(r-1)=p-1+2s$ for some integer
$0\leq s<r-1$.  Moreover, $k<(p-1)/(r-1)+2\le(p-1)/3+2<p-1$. By Lemma~\ref{lem:field_sum} and the permutation property
of $E_n(x,a)$, we have $\sum_{x\in\F_p}E_n(x,a)^k
=\sum_{x\in\F_p}x^k=0$.

For each integer $j$, let $C_j$ denote the coefficient of $u^j$ in $L_r(u)^k$, with $C_j=0$ for $|j|>k(r-1)$. Since $L_r(u)=L_r(u^{-1})$, we have $C_{-j}=C_j$.  Moreover, every exponent occurring in $L_r(u)^k$ has absolute value at most $k(r-1)=p-1+2s<p-1+2(r-1)<2(p-1)$. Hence, for each $m\in\{p-1,p+1\}$, the only multiples of $m$ among these exponents are $0,m$ and $-m$.  Since $k$ is even, it follows from Lemma~\ref{lem:root_sum} that
$$\sum_{u\in \Omega_m}L_N(u)^k=\sum_{u\in \Omega_m}L_r(u)^k
=m(C_0-C_m-C_{-m})=m(C_0-2C_m).$$
Applying the same argument as in~\eqref{eq:coeff_1}, we obtain
\begin{align*}
0=\sum_{x\in\F_p}E_n(x,a)^k
&=\frac{c^{kn}}{2}\left(\sum_{u\in \Omega_{p-1}}L_N(u)^k
+\sum_{u\in \Omega_{p+1}}L_N(u)^k\right)\\
&=\frac{c^{kn}}{2}
\left[(p-1)(C_0-2C_{p-1})+(p+1)(C_0-2C_{p+1})\right]\\
&=c^{kn}(C_{p-1}-C_{p+1}).
\end{align*}
Since $c\neq0$, we obtain $C_{p-1}\equiv C_{p+1}\pmod p$. On the other hand, note that $L_r(u)^k=u^{k(r-1)}(1+u^{-2}+\cdots+u^{-2(r-1)})^k$. Put $U=u^{-2}$. Recalling $k(r-1)=p-1+2s$,  $C_{p-1}$ and $C_{p+1}$ are the coefficients of $U^s$ and $U^{s-1}$ in
$(1+U+\cdots+U^{r-1})^k$, respectively. Therefore, $C_{p-1}-C_{p+1}$ equals the coefficient of $U^s$ in
$$(1-U)(1+U+\cdots+U^{r-1})^k=\frac{(1-U^r)^k}{(1-U)^{k-1}}.$$
We now claim that $C_{p-1}-C_{p+1}$ is precisely the coefficient of $U^s$ in $(1-U)^{-(k-1)}$. Indeed, since $s<r-1$, every nonconstant term in $(1-U^r)^k$ has degree greater than $s$, and thus only its constant term contributes to the coefficient of $U^s$ in the above expression. By the generalized binomial theorem, we have
$$(1-U)^{-(k-1)}=\sum_{j=0}^{\infty}\binom{-(k-1)}{j}(-1)^{-j}U^j
=\sum_{j=0}^{\infty}
\binom{k+j-2}{j}U^j,$$
where the second equality follows from the identity
$\binom{-(k-1)}{j}=(-1)^j\binom{k+j-2}{j}$.
By comparing the coefficients of $U^s$, we obtain
$C_{p-1}-C_{p+1}=\binom{k+s-2}{s}$. Since $k<(p-1)/3+2$ and
$s<r-1\leq (p-3)/2$, we have $0\leq s\leq k+s-2<p$, and thus
$$C_{p-1}-C_{p+1}
=\binom{k+s-2}{s}
=\frac{(k+s-2)!}{s!(k-2)!}\not\equiv0\pmod p.$$
This contradicts $C_{p-1}-C_{p+1}\equiv0\pmod p$.
Therefore, $r=2$.

It remains to consider the case $p=3$. Since $N$ is even, we have $N\equiv0\equiv\pm2\pmod2$. Thus, it suffices to show that $N\equiv2\pmod4$. By the definition of $r_m$, we have $r_2=0$ and $r_4\in\{0,2\}$. If $r_4=0$, then $r_2=r_4=0$, 
contradicting the permutation property of $E_n(x,a)$
as above. Hence $r_4=2$, which gives $N\equiv\pm2\pmod4$. This completes the proof of necessity.

We now prove the sufficiency. Suppose that
\eqref{congruence_conjecture} holds. Then $N$ is even
and so $n$ is odd. For each $m\in\{p-1,p+1\}$,
write $N=h_mm\pm2$ for some integer $h_m$.
Since $u^m=-1$ for every $u\in\Omega_m$, we have
\[
L_N(u)=\frac{u^N-u^{-N}}{u-u^{-1}}
=\pm(-1)^{h_m}\frac{u^2-u^{-2}}{u-u^{-1}}
=\pm(-1)^{h_m}(u+u^{-1}).
\]
Hence, for every $y\in S_m$, we have
$E_n(y,1)=L_N(u)=\pm(-1)^{h_m}y$, where the sign is fixed
for each $m$. Since $m$ is even, we have $(-u)^m=u^m=-1$ for every $u\in\Omega_m$. Thus, $-\Omega_m=\Omega_m$, and hence
$-S_m=S_m$. Thus, $E_n(x,1)$ permutes each of $S_{p-1}$ and $S_{p+1}$. By Lemma~\ref{lem:trace-line}(i), $E_n(x,1)$ induces a permutation of $V$. The desired result follows from Lemma~\ref{lem:permutation_equiv}.
\end{proof}

\begin{corollary}\label{cor:complete_prime}
Let $p$ be an odd prime, $a\in\F_p^*$, and $n$ be a
positive integer. Then $E_n(x,a)$ permutes $\F_p$
if and only if one of the following conditions holds:

(i) $a\in\F_p^*$ is a square element and
\[
\begin{cases}
n+1\equiv\pm2\pmod p,\\
n+1\equiv\pm2\pmod{\dfrac{p-1}{2}},\\
n+1\equiv\pm2\pmod{\dfrac{p+1}{2}};
\end{cases}
\]

(ii) $a\in\F_p^*$ is a nonsquare element and
\[
\begin{cases}
n+1\equiv\pm2\pmod{p-1},\\
n+1\equiv\pm2\pmod{p+1}.
\end{cases}
\]
\end{corollary}
\begin{proof}
If $a$ is a nonzero square, choose $c\in\F_p^*$ such
that $c^2=a$. By $E_n(cx,a)=c^nE_n(x,1)$, the polynomial $E_n(x,a)$ permutes $\F_p$ if and only if $E_n(x,1)$ does. The desired characterization then follows from Cohen's result~\cite{Cohen}. If $a$ is a nonsquare, the assertion follows directly from Theorem~\ref{thm:QD}.
\end{proof}

\begin{remark}
For $p=2$, Qu and Ding~\cite[Theorem 3.2]{QuDing}
proved that $E_n(X,1)$ permutes $\F_2$ if and only if
$n\equiv1,2,3\pmod6$.
Together with Corollary~\ref{cor:complete_prime}
and the trivial case $a=0$, this completes the
classification of permutation DPSK over all prime fields.
\end{remark}

Indeed, the sufficiency part of the proof of Theorem~\ref{thm:QD} holds over any finite field of odd characteristic. Thus, we have the following proposition.

\begin{proposition}\label{pro:suffic}
Let $q=p^e$ be an odd prime power, where $e\geq1$, and let $a\in\mathbb{F}_q^*$ be a nonsquare. If $n+1\equiv\pm2\pmod{q-1}$ and
$n+1\equiv\pm2\pmod{q+1}$, then $E_n(x,a)$ permutes $\mathbb{F}_q$.
\end{proposition}

\begin{remark}\label{rem:example}
The congruence conditions in
Proposition~\ref{pro:suffic} are not necessary in
general over extension fields. We give two examples.

First, let $q=9$ and $n=3$. Then $E_3(X,1)=X^3+X$. This polynomial is $\mathbb F_3$-linear and induces a permutation of the subspace $V=\{y\in\F_9:y^9=-y\}$. Indeed, for every $y\in V$, we have $E_3(y,1)^9=-E_3(y,1)$, and thus $E_3(V,1)\subseteq V$. Moreover, if $y\in V$ and $E_3(y,1)=0$, then $y(y^2+1)=0$. Since $-1$ is a square in $\mathbb F_9$ and $V\cap\mathbb F_9=\{0\}$, we obtain $y=0$.
Thus, by Lemma~\ref{lem:permutation_equiv}, $E_3(X,a)$ permutes $\mathbb F_9$ for every nonsquare $a\in\mathbb F_9^*$. However, $n+1=4$ does not satisfy the congruence conditions in Proposition~\ref{pro:suffic}.

Next, let $q=25$ and $n=117$. We show that
$E_{117}(X,a)$ permutes $\mathbb F_{25}$ for every
nonsquare $a\in\mathbb F_{25}^*$.
For $m\in\{24,26\}$ and $y=u+u^{-1}\in S_m$,
the functional identity gives
$E_{117}(y,1)=y$ if $m=24$, and
$E_{117}(y,1)=E_{11}(y,1)$ if $m=26$.
It remains to show that $E_{11}(X,1)$ permutes
$S_{26}$.

For $u\in\Omega_{26}$, put
$v=(u+1)/(u-1)$. Since $u^{26}=-1$,
we have $v^{25}=-v^{-1}$, and hence
$v\in\Omega_{26}$. Moreover, this transformation
is bijective on $\Omega_{26}$.
Since $(u^{13})^2=-1=4$ in $\mathbb F_5$,
we obtain
\[
E_{11}(u+u^{-1},1)
=u^{13}\frac{u^2+1}{u^2-1}
=\pm(v+v^{-1}).
\]
As $v$ runs through $\Omega_{26}$, $v+v^{-1}$ runs through $S_{26}$. Since $E_{11}(X,1)$ is odd and $-S_{26}=S_{26}$,
it follows that $E_{11}(S_{26},1)=S_{26}$.
Therefore, $E_{117}(X,1)$ permutes $V=S_{24}\uplus S_{26}$.
The desired assertion follows from Lemma~\ref{lem:permutation_equiv}. However, $118\equiv-12\pmod{26}$, so the
congruence conditions in Proposition~\ref{pro:suffic}
are not satisfied.

These examples show that the sufficient congruence
conditions in Proposition~\ref{pro:suffic} are not
necessary over arbitrary finite field extensions.
\end{remark}

\section{Conclusion }
In this paper, we resolved the Qu--Ding conjecture
on DPSK with nonsquare parameters.  Combining our result with Cohen's characterization for nonzero square parameters
in odd characteristic, Qu and Ding's result in
characteristic two, and the trivial case $a=0$, we obtain a complete characterization of DPSK over prime fields. Our approach reduces the permutation problem to a trace-zero subspace of a quadratic extension and establishes the necessity of the two congruence conditions using power sums and coefficient computations.

A natural direction for further research is to derive a complete characterization of permutation properties of $E_n(X,a)$ over finite fields $\mathbb F_{p^e}$ with $e>1$. The exceptional examples given in Remark~\ref{rem:example} show that the congruence conditions obtained for prime fields fail to be necessary in general over extension fields, indicating that further conditions are required for a full classification.

\section*{Declarations}
\begin{conflict of interest} {\rm There is no conflict of interest.}
\end{conflict of interest}

\noindent{\bf Funding}	The research of Pingzhi Yuan is partially supported by the National Natural Science Foundation of China (Grant Nos. 12571003 and 12171163).

\bibliographystyle{plain}
\bibliography{references}

\end{document}